\documentclass[11pt]{amsart}
\usepackage{amsmath,amssymb}
\newtheorem{maintheorem}{Theorem}

\newtheorem{theorem}{Theorem}[section]
\newtheorem{lemma}[theorem]{Lemma}
\newtheorem{proposition}[theorem]{Proposition}

\theoremstyle{remark}

\newcommand{\dec}{\ell_p^{\downarrow}}
\title{Arithmetic and conjugate means}
\author{Daniel N\'u\~nez-Alarc\'on}
\address{Departamento de Matem\'aticas, Universidad Nacional de Colombia, Bogot\'a, 111321, Colombia}
\author{Daniel M. Pellegrino}
\address{Departamento de Matem\'atica, Universidade Federal da Para\'iba, Jo\~ao Pessoa, PB, Brazil}
\subjclass[2020]{Primary 26D15; Secondary 47B37, 46E30}
\keywords{Arithmetic means, conjugate means, sharp constants, critical exponent}
\begin{document}
\begin{abstract}
Given a sequence $x=(x_n)$ of nonnegative numbers, consider its arithmetic
means and their conjugates,
\[
 a_n=\frac{x_1+\cdots+x_n}{n},\qquad b_n=\sum_{k=n}^\infty\frac{x_k}{k}.
\]
How large can $\|a\|_p/\|b\|_p$ be?
Bennett [\textit{Mem. Amer. Math. Soc.} \textbf{120} (1996), no.~576]
answered this question for $p\geq2$. We settle the remaining case $1<p<2$.
There is a critical exponent $p_*$ such that the best constant is $1/(p-1)$
for $1<p\leq p_*$. For $p_*<p<2$, the constant is strictly larger,
and we give a formula which determines it to any prescribed accuracy.
We also characterize the exponents for which the best constant is attained.
\end{abstract}
\maketitle
\section{Introduction}
The comparison of the arithmetic and geometric means is a classical
inequality between means. Here we consider a different comparison, involving
the arithmetic means of a sequence of nonnegative numbers and their conjugates.
For such a sequence $x=(x_k)$, put
\[
 (Cx)_n=\frac{x_1+\cdots+x_n}{n},\qquad
 (C^*x)_n=\sum_{k=n}^\infty\frac{x_k}{k}.
\]
The term conjugate refers to the fact that the two matrices are transposes
of one another. Bennett [\textit{Mem. Amer. Math. Soc.} \textbf{120} (1996), no.~576, Section~10] asked how the
$\ell_p$-norms of these two sequences compare.

Hardy's inequality \cite[Theorem~326]{HLP} and duality give the boundedness of $C,C^*:\ell_p\to\ell_p$ for $1<p<\infty$. Let $A_p$ be the least constant in
\begin{equation}\label{ineq}
 \|Cx\|_p\leq A_p\|C^*x\|_p\qquad(x\geq0,\ C^*x\in\ell_p).
\end{equation}
Write $\zeta(p)=\sum_{n\geq1}n^{-p}$. The elementary lower bound $A_p\geq\zeta(p)^{1/p}$ follows from Lemma~\ref{reduction}. Bennett \cite[Theorem~10.8]{B} proved that
\begin{equation}\label{bennett}
 A_p=\zeta(p)^{1/p}\qquad(2\leq p<\infty).
\end{equation}
For $1<p<2$, Kolyada \cite[Remark~3.2]{K} established the bounds
\begin{equation}\label{known}
 M_p:=\frac1{p-1}\leq A_p\leq\frac{\zeta(p)^{1/p}}{(p-1)^{1-1/p}}.
\end{equation}
The problem in this range is also discussed by Boza and Soria \cite[Corollary~2.3]{BS}. For the integral analogues of $C$ and $C^*$ on the positive half-line, Kolyada \cite[Theorem~1.1]{KC} showed that $M_p$ is the sharp constant throughout $1<p<2$.

\begin{maintheorem}\label{main}
There is a unique $p_*\in(13/10,3/2)$ such that
\[
 A_p=M_p\quad(1<p\leq p_*),\qquad A_p>M_p\quad(p_*<p<2).
\]
For $1<p<2$, equality in \eqref{ineq} is possible for a nonzero sequence
if and only if $p>p_*$.
\end{maintheorem}

Thus the comparison of the two sequences of means gives rise to a
phenomenon absent from the corresponding problem for functions: the
best discrete bound agrees with the continuous one up to a certain
exponent, and only beyond that exponent can equality be attained.
Theorem~\ref{rootthm} determines $p_*$ by a scalar equation. Theorem~\ref{finite} gives a formula for $A_p$ with an explicit error bound, so that for each $p$ in $(1,2)$ the constant can be determined to any prescribed accuracy.

\section{Preliminaries}\label{controls}
The conjugate means are particularly convenient variables for the problem. Write $\dec$ for the cone of nonnegative decreasing sequences in $\ell_p$, let $(Sy)_n=y_{n+1}$, and regard $T=C-S$ as an operator from $\ell_p$ to $\ell_p$.
\begin{lemma}[{Boza and Soria \cite[proof of Corollary~2.3]{BS}}]\label{reduction}
For $1<p<\infty$,
\begin{equation}\label{cone}
 A_p=\sup_{0\ne y\in\dec}\frac{\|Ty\|_p}{\|y\|_p}.
\end{equation}
The supremum may be restricted to sequences of finite support. Moreover, $A_p\geq\zeta(p)^{1/p}$.
\end{lemma}
\begin{proof}
If $y=C^*x$, then $x_n=n(y_n-y_{n+1})$ and summation gives $Cx=Ty$. Conversely, for any $y\in\dec$, this choice of $x$ gives $C^*x=y$, since $y_n\to0$. Truncating $y$ and using the boundedness of $C$ on $\ell_p$, we may restrict the supremum in \eqref{cone} to sequences of finite support. Taking $y=e_1$ gives the asserted lower bound.
\end{proof}

Fix $1<p<2$ and put
\[
 r=p-1,\qquad a_p=p^{2-p}/r,\qquad h_p=M_p^p/a_p.
\]
For $y\in\dec$ with $y_1=1$, put $s_n=(Cy)_n$. Since $0\le y_{n+1}\le s_n$, we may write $y_{n+1}=s_n(1-t_n)$, $0\le t_n\le1$. Put $u_n=pt_n$. 
\begin{lemma}\label{coordinates}
In these variables $s_1=1$ and
\begin{equation}\label{rec}
 s_{n+1}=s_n\left(1-\frac{u_n}{p(n+1)}\right),\qquad
 u_{n+1}\geq\frac{nu_n}{n+1-u_n/p}.
\end{equation}
Conversely, any sequence $(u_n)$ in $[0,p]$ satisfying \eqref{rec} determines a nonnegative decreasing sequence $y$ (not necessarily in $\ell_p$).

Put
\[
 \Phi_p(u)=\frac{p-1}{p^2}\left[u^p-\left(\frac{p-u}{p-1}\right)^p\right],
 \qquad 0\le u\le p.
\]
Then $\Phi_p(0)=-h_p$, $\Phi_p(1)=0$ and $\Phi'_p(1)=1$. If $y\in\dec$, then
\begin{equation}\label{functional}
 \frac{\|Ty\|_p^p-M_p^p\|y\|_p^p}{a_p}
     =\sum_{n\ge1}s_n^p\Phi_p(u_n)-h_p .
\end{equation}
\end{lemma}
\begin{proof}
The identity $s_{n+1}=(ns_n+y_{n+1})/(n+1)$ gives the first relation in \eqref{rec}; substituting the definitions into $y_{n+2}\leq y_{n+1}$ gives the second. The same identities prove the converse by recursion. The assertions about $\Phi_p$ follow by substitution and differentiation. Substituting $(Ty)_n=s_nu_n/p$ and $y_{n+1}=s_n(1-u_n/p)$ gives \eqref{functional}. The series converges absolutely since $Cy,y\in\ell_p$.
\end{proof}

\section{Some technical lemmas}
\subsection{Comparison of exponents}
\begin{lemma}\label{scalar}
If $13/10\leq p<q<2$, then $\Phi_p(u)\leq\Phi_q(u)$ for $0\leq u\leq p$.
\end{lemma}
\begin{proof}
Write $v=(p-u)/r$. Differentiation with $u$ fixed gives
\begin{align}
 \Phi_p'(u)&=\frac{ru^r+v^r}{p},\notag\\
 p^2\partial_p\Phi_p'(u)
 &=u^r(1+pr\log u)+v^r[-1+p(\log v+v^{-1}-1)].\label{deriv}
\end{align}
If $u\geq1$, then $u\geq v$, and the right side of \eqref{deriv} is nonnegative because $\log v+v^{-1}-1\geq0$.

Suppose $0<u<1$. Put $d=1-u$, so $v=1+d/r$. It suffices to show
\begin{equation}\label{D}
 (u/v)^r(1+pr\log u)_++p(\log v+v^{-1}-1)\leq1,
\end{equation}
where $w_+=\max(w,0)$. For fixed $d$, each of the two summands decreases with $r$. Indeed, the logarithmic derivative of $(u/v)^r$ is $\log(u/v)+d/(r+d)<0$, and $(1+pr\log u)_+$ decreases with $r$. The derivative of the second summand is
\[
 \log v+v^{-1}-1-\frac p r(1-v^{-1})^2\leq0.
\]
Indeed, $\log v\leq v-1$ gives $\log v+v^{-1}-1\leq v(1-v^{-1})^2$, and $v\leq p/r$. It suffices, then, to take $r=3/10$ and $p=13/10$.

For $v\geq1$ and $z=(v-1)/(v+1)$, integration of the geometric series yields
\begin{equation}\label{logbound}
 2z\leq\log v\leq2z+\frac{2z^3}{3(1-z^2)}.
\end{equation}
For $v>1$ it follows that
\[
 \frac{\log v+v^{-1}-1}{v-1}
 \leq\frac{z(1-2z/3)}{1+z}<\frac3{13},
\]
since $26z^2-30z+9>0$. As $d=r(v-1)$, the second term in \eqref{D} is at most $d$.

For the first term put $L=-\log u$. If $39L/100\geq1$ the term vanishes. Otherwise, since $e^L\geq1+L$, we have $d\geq L/(1+L)$. The lower bound in \eqref{logbound}, applied to $v$ and to $(1-39L/100)^{-1}$, gives
\begin{align*}
 \log\frac{(u/v)^r(1+pr\log u)}{u}
 &\leq \frac7{10}L-\frac{78L}{200-39L}
          -\frac{3L}{3+8L}\\
 &=-\frac{L(2184L^2-5311L+4140)}{10(200-39L)(3+8L)}\leq0.
\end{align*}
The quadratic in the numerator has negative discriminant. Thus the first term in \eqref{D} is at most $u$, and the second is at most $1-u$.

Hence $\partial_p\Phi'_p(u)\leq0$ to the left of $1$, and $\partial_p\Phi'_p(u)\geq0$ to its right. Since $\Phi_p(1)=0$, integration from $1$ proves the assertion, with the endpoints following by continuity.
\end{proof}

The sum on the right of \eqref{functional} isolates the difference between the discrete and continuous bounds. For $1<p<2$ put
\begin{equation}\label{defV}
 V(p)=\sup_{\substack{y\in\dec\\y_1=1}}\sum_{n\geq1}s_n^p\Phi_p(u_n).
\end{equation}
\begin{lemma}\label{criterion}
For $1<p<2$, $V(p)>0$ and
\begin{equation}\label{equiv}
 A_p>M_p\quad\Longleftrightarrow\quad V(p)>h_p.
\end{equation}

\end{lemma}
\begin{proof}
Take $y=e_1$ to obtain positivity; the equivalence follows from \eqref{functional} and homogeneity. Finiteness follows from Proposition~\ref{boundaryprop} below.
\end{proof}

\begin{proposition}\label{transport}
If $13/10\leq p<q<2$, then $V(p)\leq V(q)$.
\end{proposition}
\begin{proof}
Take $0<b<V(p)$ and $y\in\dec$, with $y_1=1$, for which the sum in \eqref{defV} exceeds $b$. Write $P_j=\sum_{n=1}^j s_n^p\Phi_p(u_n)$ and let $N$ be the first index with $P_N>b$. Thus $P_N-P_j>0$ for $j<N$.

At exponent $q$ retain $u_1,\ldots,u_N$ and write $\widetilde s_n$ for the corresponding means. Since the right side of the second inequality in \eqref{rec} decreases when $p$ is replaced by $q$, these choices are admissible. Also
\[
 \left(1-\frac{u}{p(n+1)}\right)^p
 \leq\left(1-\frac{u}{q(n+1)}\right)^q
 \qquad(0\leq u\leq p),
\]
since $z\log(1-c/z)$ is increasing for $z>c\geq0$. The ratios $R_n=\widetilde s_n^q/s_n^p$ therefore increase with $n$, with $R_1=1$. Lemma~\ref{scalar} and summation by parts give
\begin{align*}
 \sum_{n=1}^N\widetilde s_n^q\Phi_q(u_n)
 &\geq\sum_{n=1}^NR_ns_n^p\Phi_p(u_n)\\
 &=P_N+\sum_{k=2}^N(R_k-R_{k-1})(P_N-P_{k-1})\\
 &\geq P_N>b.
\end{align*}
Set $u_n=q$ for $n>N$. This extension is admissible, the resulting sequence has finite support, and all the additional summands are nonnegative. $V(q)>b$, and the proposition follows.
\end{proof}

\subsection{A boundary estimate}\label{bounds}
We seek an estimate for the sum in \eqref{functional} which depends only on the first term of $y$. For this purpose write $g_p(t)=\Phi_p(pt)$, $0\leq t\leq1$, and put
\[
 c_p=\frac{p-1}{2p},\qquad B_p=\frac p{1-2^{-p}}-2.
\]
For a normalized sequence as in Section~\ref{controls}, $t_n=u_n/p$. In particular,
\begin{equation}\label{trec}
 s_{n+1}=s_n(1-t_n/(n+1)),\qquad
 t_{n+1}\geq\frac{nt_n}{n+1-t_n}.
\end{equation}
\begin{lemma}\label{telescoping}
If positive numbers $b_n$ satisfy
\begin{equation}\label{bell}
 g_p(t)+b_{n+1}(1-t/(n+1))^p\leq b_n\qquad(0\leq t\leq1),
\end{equation}
then
\begin{equation}\label{bound}
 \|Ty\|_p^p\leq M_p^p\|y\|_p^p+a_p(b_1-h_p)y_1^p\qquad(y\in\dec).
\end{equation}
\end{lemma}
\begin{proof}
Multiply \eqref{bell} by $s_n^p$ and use \eqref{trec}. The sum of the terms $s_n^pg_p(t_n)$ through $N$ is at most $b_1-b_{N+1}s_{N+1}^p\leq b_1$. Now use \eqref{functional} and homogeneity.
\end{proof}

\begin{lemma}\label{barriers}
For $1<p<2$, the numbers $b_n=n+B_p$ satisfy \eqref{bell}. Moreover,
\begin{equation}\label{lowerbarrier}
 (n+1+c_p)(1-1/(p(n+1)))^p\geq n+c_p.
\end{equation}
\end{lemma}
\begin{proof}
The function
\[
 H(r)=\log h_{1+r}=-r\log r-(1-r)\log(1+r)
\]
is concave, since $H''(r)=(r-1)/(r(1+r)^2)<0$. It vanishes at $0$ and $1$ (by continuity), so $h_p\geq1$. We have
\begin{equation}\label{tangent}
 g_p(t)\leq pt-1\qquad(0\leq t\leq1).
\end{equation}
The two sides agree to first order at $t=1/p$. The sign of $g_p''(t)$ is that of $t^{p-2}-M_p^p(1-t)^{p-2}$, which decreases strictly from $+\infty$ to $-\infty$ and is negative at $1/p$. Hence the maximum of $g_p(t)-(pt-1)$ occurs at $0$ or at $1/p$. At $0$ it is $1-h_p\leq0$.

For $0\leq z\leq1/2$,
\[
 pz-[1-(1-z)^p]\leq B_p z[1-(1-z)^p].
\]
In fact, the ratio of the left side to $z[1-(1-z)^p]$ is increasing: the numerator divided by $z^2$ is increasing by the binomial expansion, while $[1-(1-z)^p]/z$ decreases by concavity. At $z=1/2$ the ratio is $B_p$. Take $z=t/(n+1)$ and $Q=1-(1-z)^p$. Since $B_p\geq0$ and $t\leq1$, the last estimate yields $pt\leq(n+1+B_p)Q$. Together with \eqref{tangent} this gives \eqref{bell}.

For \eqref{lowerbarrier}, put $x=1/(n+1)$ and expand $(1+c_px)(1-x/p)^p$. Its terms of degree zero and one are $1+(c_p-1)x$, the coefficient of $x^2$ vanishes, and all higher coefficients are nonnegative. This is \eqref{lowerbarrier}.
\end{proof}

\begin{proposition}\label{boundaryprop}
For $1<p<2$, $V(p)\leq1+B_p$ and
\begin{equation}\label{boundary}
 \|Ty\|_p^p\leq M_p^p\|y\|_p^p+D_p y_1^p,
 \qquad D_p=a_p(1+B_p-h_p)_+.
\end{equation}
\end{proposition}
\begin{proof}
Apply Lemma~\ref{telescoping} with the upper barrier from Lemma~\ref{barriers}; the telescoping estimate also gives the bound on $V(p)$.
\end{proof}

\begin{lemma}\label{small}
If $1<p\leq13/10$, then $h_p>1+B_p$, and hence $A_p=M_p$.
\end{lemma}
\begin{proof}
The function $B_p$ is increasing and convex for $p>1$. For the convexity, put $k=\log2$; the second derivative of $p/(1-e^{-kp})$ has the sign of $(kp-2)+(kp+2)e^{-kp}$, which is positive for $p>0$ by differentiation. Monotonicity follows from $e^{kp}>1+kp$.

By convexity, $B_{1+r}\leq (19/30)r$ for $0\leq r\leq3/10$, since $B_{13/10}<19/100$. The latter inequality follows from $2^{-13/10}<89/219$, by taking tenth powers. The function
\[
 H(r)-\log(1+19r/30)
\]
is strictly concave on $(0,3/10)$: indeed $-H''(r)\geq (7/10)/[(3/10)(13/10)^2]>1$, whereas the second derivative of $-\log(1+19r/30)$ is less than one. It vanishes at $0$ and is positive at $3/10$, since $h_{13/10}>119/100$ (raise both sides to the tenth power). Hence $h_{1+r}>1+B_{1+r}$ throughout this interval. The lemma follows from \eqref{bound} and \eqref{known}.
\end{proof}

\begin{lemma}\label{tail}
Fix $1<p<2$ and an integer $N\geq1$. For $1/p<t\leq1$ put
\[
 W_N(t)=1,\qquad W_n(t)=\prod_{k=N+1}^{n}(1-t/k)^p\quad(n>N).
\]
There is a positive continuous function $L_N(t)$ on a neighborhood of $1/p$ such that
\begin{equation}\label{tailasy}
 W_n(t)=L_N(t)n^{-pt}(1+O(n^{-1})),
\end{equation}
locally uniformly in $t$. Furthermore,
\begin{equation}\label{tailvalue}
 \lim_{t\downarrow1/p}g_p(t)\sum_{n=N}^\infty W_n(t)
 =L_N(1/p)\geq N+c_p.
\end{equation}
\end{lemma}
\begin{proof}
The identity
\[
 W_n(t)=\left(\frac{\Gamma(n+1-t)\Gamma(N+1)}
 {\Gamma(n+1)\Gamma(N+1-t)}\right)^p
\]
and the asymptotic formula for the quotient of two gamma functions give \eqref{tailasy}, with
\begin{equation}\label{gamma}
 L_N(t)=\left(\frac{\Gamma(N+1)}{\Gamma(N+1-t)}\right)^p.
\end{equation} Since $g_p(1/p)=0$ and $g_p'(1/p)=p$, it follows from the integral test that the limit on the left in \eqref{tailvalue} is $L_N(1/p)$. Finally, \eqref{lowerbarrier} shows that $(n+c_p)W_n(1/p)$ is increasing with $n$. Its limit is $L_N(1/p)$ and its initial value is $N+c_p$.
\end{proof}

\begin{lemma}\label{lowerV}
For $1<p<2$,
\begin{equation}\label{Vlower}
 V(p)\geq1+c_p.
\end{equation}
In particular, $V(3/2)\geq7/6>2/\sqrt3=h_{3/2}$.
\end{lemma}
\begin{proof}
Taking $t_n=t>1/p$ for every $n$ gives an admissible sequence in $\dec$: it is decreasing by \eqref{trec} and belongs to $\ell_p$ by \eqref{tailasy}. Lemma~\ref{tail}, with $N=1$, gives the first assertion upon letting $t\downarrow1/p$. Substitution of $p=3/2$ gives the second.
\end{proof}

\section{The critical exponent}\label{root}
The boundary estimate comes from choosing a suitable sequence of coefficients in \eqref{bell}. We now determine the coefficients by successive maximization. Throughout this section $I=[13/10,3/2]$. For $n\geq1$, let
\begin{equation}\label{F}
 \mathcal F_{p,n}(b)=\max_{0\leq t\leq1}\{g_p(t)+b(1-t/(n+1))^p\}.
\end{equation}
For $N>1$ define $d_{n,N}$ and $e_{n,N}$ backwards by
\begin{equation}\label{rootrec}
 \begin{gathered}
 d_{N,N}=N+c_p,\qquad e_{N,N}=N+B_p,\\
 d_{n,N}=\mathcal F_{p,n}(d_{n+1,N}),\qquad
 e_{n,N}=\mathcal F_{p,n}(e_{n+1,N})\quad(n<N).
 \end{gathered}
\end{equation}
We suppress $p$ in the notation. 

\begin{theorem}\label{rootthm}
The limit $D(p)=\lim_{N\to\infty}d_{1,N}$ exists uniformly for $p\in I$, and
\begin{equation}\label{error}
 0\leq D(p)-d_{1,N}\leq\frac{2(B_p-c_p)}{N+1}.
\end{equation}
For $13/10\leq p<3/2$, $D(p)=V(p)$. The critical exponent in Theorem~\ref{main} is the unique solution in $(13/10,3/2)$ of
\begin{equation}\label{exactroot}
 D(p)=\frac{(p-1)^{1-p}}{p^{2-p}}.
\end{equation}
Each maximum in \eqref{rootrec} is given by a unique scalar root in $(1/p,1)$.
\end{theorem}

\begin{lemma}\label{uniquemax}
Let $p\in I$ and $k=n+1$. If $k+c_p\leq b\leq k+B_p$, the function in \eqref{F} has a unique maximum at a point $\tau\in(1/p,1)$. It is the unique root in this interval of
\begin{equation}\label{rootcondition}
 R_{p,k}(t):=\frac{t^{p-1}+M_p^p(1-t)^{p-1}}{a_p(1-t/k)^{p-1}}=\frac b k.
\end{equation}
\end{lemma}
\begin{proof}
For $p\in I$ we have
\begin{equation}\label{rootbasic}
 c_p<B_p<r/p,\qquad h_p>1+B_p-c_p,\qquad 2^r<a_p.
\end{equation}
The first follows from convexity of $B_p$, $B'_1=2-2\log2>1/2$, and $B_{3/2}=(3\sqrt2-2)/7<1/3$. Here $\log2<3/4$ follows from \eqref{logbound} with $z=1/3$. Indeed $B_p>r/2$ and $B_p<(2/3)r\leq r/p$. The derivative
\[
 H'(r)=\log((1+r)/r)-2/(1+r)
\]
is negative at $r=3/10$: by \eqref{logbound} with $z=5/8$,
\[
 \log(13/3)\leq\frac54+\frac{125}{468}<\frac{20}{13}.
\]
Since $H''(r)<0$ for $0<r<1$, $H'$ decreases thereafter. Thus $h_p$ decreases on $I$. Also $B_p-c_p$ increases there, since $c_p'=1/(2p^2)<1/2$. At $p=3/2$ the middle inequality in \eqref{rootbasic} reduces to $2/\sqrt3>(23+18\sqrt2)/42$, which follows, for example, from $\sqrt2<99/70$ and $2/\sqrt3>577/500$ (both by squaring), since $(23+18\cdot99/70)/42<577/500$. The last inequality in \eqref{rootbasic} follows from $2^r\leq\sqrt2<2\leq1/r\leq a_p$.

The derivative of the function in \eqref{F} has the sign of $R_{p,k}(t)-b/k$. Differentiation gives
\begin{equation}\label{Rderiv}
 R_{p,k}'(t)=\frac{r}{a_p(1-t/k)^{r+1}}
 \big[t^{r-1}-M_p^p(1-1/k)(1-t)^{r-1}\big].
\end{equation}
The expression in brackets decreases from $+\infty$ to $-\infty$. In particular $R_{p,k}$ first increases and then decreases, and it decreases on $[1/p,1]$ since $r^2<1-1/k$. By Bernoulli's inequality and \eqref{rootbasic},
\[
 R_{p,k}(1/p)=(1-1/(pk))^{-r}>1+B_p/k\geq b/k,
 \qquad R_{p,k}(1)\leq2^r/a_p<1.
\]
There is just one root in $(1/p,1)$, and the maximum can occur only at that root or at $0$. By \eqref{lowerbarrier}, the value at $1/p$ is at least $n+c_p$, whereas the value at $0$ is $b-h_p\leq k+B_p-h_p<n+c_p$. This proves the lemma.
\end{proof}

\begin{lemma}\label{convergence}
The two recursions satisfy \eqref{brackets} and \eqref{contraction} below. For each fixed $n$ they converge uniformly on $I$ to a common continuous limit $d_n$, satisfying \eqref{limitrec}. In particular $D=d_1$ satisfies \eqref{error}.
\end{lemma}
\begin{proof}
The map in \eqref{F} is increasing in $b$. Lemma~\ref{barriers} yields
\[
 \mathcal F_{p,n}(n+1+c_p)\geq n+c_p,\qquad
 \mathcal F_{p,n}(n+1+B_p)\leq n+B_p.
\]
Thus the two recursions satisfy
\begin{equation}\label{brackets}
 n+c_p\leq d_{n,N}\leq e_{n,N}\leq n+B_p.
\end{equation}
For fixed $n$, $d_{n,N}$ increases with $N$ and $e_{n,N}$ decreases with $N$. For $k+c_p\leq b\leq b'\leq k+B_p$, evaluate the difference of the two maxima at the maximizing argument for $b'$. Lemma~\ref{uniquemax} gives
\[
 0\leq\mathcal F_{p,n}(b')-\mathcal F_{p,n}(b)
 \leq(b'-b)(1-1/(pk))^p\leq(b'-b)e^{-1/k}.
\]
Consequently
\begin{equation}\label{contraction}
 0\leq e_{n,N}-d_{n,N}\leq(B_p-c_p)\exp\left(-\sum_{k=n+1}^{N}\frac1k\right)
 \leq(B_p-c_p)\frac{n+1}{N+1}.
\end{equation}
The two sequences have a common limit $d_n(p)$, uniformly on $I$ for each fixed $n$. Each finite maximum is continuous in its parameters, so $d_n$ is continuous and
\begin{equation}\label{limitrec}
 d_n=\mathcal F_{p,n}(d_{n+1}),\qquad n+c_p\leq d_n\leq n+B_p.
\end{equation}
In particular $D=d_1$ is continuous and satisfies \eqref{error}.
\end{proof}

\subsection{Admissibility of the maximizing arguments}
The maximizers in \eqref{F} satisfy the monotonicity condition in \eqref{trec}.

\begin{lemma}\label{admissible}
For either recursion in \eqref{rootrec}, the maximizing arguments at any two consecutive steps satisfy \eqref{trec}. The same holds for the maximizing arguments in \eqref{limitrec}.
\end{lemma}
\begin{proof}
Write $k=n+1$ and denote the maximizing arguments at $n$ and $n+1$ by $t$ and $t'$. Write $b$ for the coefficient at index $n+1$. From \eqref{rootcondition} at $n$ we have
\begin{equation}\label{bbfirst}
 a_p b=\frac{k^{r+1}[t^r+M_p^p(1-t)^r]}{(k-t)^r}.
\end{equation}
At index $n+1$, eliminating the coefficient of $(1-t'/(k+1))^p$ by the first-order equation gives
\begin{equation}\label{bbsecond}
 a_p b=(k+1)(t')^r+kM_p^p(1-t')^r.
\end{equation}
We have $v=(k-1)t/(k-t)\leq t'$. This is immediate if $v\leq1/p$. Otherwise, the function $\psi(z)=(k+1)z^r+kM_p^p(1-z)^r$ is strictly decreasing on $[1/p,1]$, because $r^2<k/(k+1)$. Since $1-v=k(1-t)/(k-t)$, \eqref{bbfirst} gives
\[
 \psi(v)-a_pb=\frac{[(k+1)(k-1)^r-k^{r+1}]t^r}{(k-t)^r}\geq0.
\]
Indeed, $r\leq1/2$ and
$(1+1/k)(1-1/k)^{1/2}>1$ for $k\geq2$, as is seen by squaring. By \eqref{bbsecond} and the monotonicity of $\psi$, $v\leq t'$. 
\end{proof}

\begin{lemma}\label{terminallemma}
For fixed $p\in[13/10,3/2)$ and all sufficiently large $n$, the maximizing argument $t$ in \eqref{F}, with $n+1+c_p\leq b\leq n+1+B_p$, satisfies \eqref{terminal2} below.
\end{lemma}
\begin{proof}
Put $T_n=(n+1)/(pn+1)$. Direct substitution in \eqref{rootcondition} gives
\begin{equation}\label{terminal}
 R_{p,n+1}(T_n)=\frac{1+r(1+1/n)^r}{p}
 \leq1+\frac{r^2}{pn}<1+\frac{c_p}{n+1}.
\end{equation}
The first inequality is concavity of $z^r$, and the second holds once $2r(n+1)<n$. Since $R_{p,n+1}$ decreases on $[1/p,1]$, the maximizing argument $t$ in \eqref{F} satisfies $t<T_n$ for sufficiently large $n$; that is,
\begin{equation}\label{terminal2}
 \frac{nt}{n+1-t}<\frac1p.
\end{equation}

\end{proof}

\subsection{Proof of Theorem~\ref{rootthm}}
\begin{proof}[Proof of Theorem~\ref{rootthm}]
Lemmas~\ref{uniquemax} and \ref{convergence} give the assertions about the maxima and the convergence. By \eqref{limitrec} the numbers $d_n$ satisfy \eqref{bell}, so $V(p)\leq d_1(p)$. For the converse take $p<3/2$ in $I$, and fix $N$ sufficiently large for \eqref{terminal2} at $n=N-1$. Let $t_1,\ldots,t_{N-1}$ be the maximizing arguments for $d_{n,N}$. By Lemma~\ref{admissible} they satisfy \eqref{trec}, and \eqref{terminal2} allows us to extend them by $t_n=t>1/p$ for $n\geq N$. The resulting sequence is in $\dec$ by \eqref{tailasy}. The finite recursion gives
\[
 d_{1,N}=\sum_{n=1}^{N-1}s_n^pg_p(t_n)+s_N^p(N+c_p).
\]
The contribution of the appended tail tends to $s_N^p L_N(1/p)$ as $t\downarrow1/p$. By Lemma~\ref{tail}, this is at least $s_N^p(N+c_p)$. Hence $V(p)\geq d_{1,N}$. Let $N\to\infty$ to obtain $V(p)=D(p)$.

On $I$, $h_p$ decreases strictly. On $[13/10,3/2)$, $D(p)$ is nondecreasing by Proposition~\ref{transport}, and by continuity it is nondecreasing on all of $I$. At the left endpoint, Lemma~\ref{small} and \eqref{brackets} give $D(p)<h_p$. At the right endpoint, \eqref{brackets} gives $D(p)\geq7/6>2/\sqrt3=h_p$. Thus $D-h$ has a unique zero in the interior of $I$. Equation \eqref{equiv} gives $A_p=M_p$ to the left of this zero and $A_p>M_p$ to its right within $I$. For $p\leq13/10$ use Lemma~\ref{small}; for $p\geq3/2$ use \eqref{Vlower} at $3/2$, Proposition~\ref{transport}, and the fact that $h_p$ decreases on $[13/10,2)$. This proves the theorem and the asserted comparison of $A_p$ and $M_p$.
\end{proof}

\section{Proof of Theorem~\ref{main}}\label{attain}
\subsection{Attainment}
The first term of a decreasing sequence plays a special role in the norm comparison. Below the critical exponent it accounts for a strict deficit in the sharp inequality; above it, the boundary estimate forces normalized maximizing sequences to have nonzero weak limits.
\begin{proposition}\label{strictboundary}
If $1<p<p_*$, there is a $\delta_p>0$ such that
\[
 \|Ty\|_p^p\leq M_p^p\|y\|_p^p-\delta_p y_1^p\qquad(y\in\dec).
\]
\end{proposition}
\begin{proof}
For $p\leq13/10$, take $\delta_p=a_p(h_p-1-B_p)>0$ by Lemma~\ref{small} and \eqref{bound}. For $13/10<p<p_*$, take $\delta_p=a_p(h_p-D(p))>0$ by Theorem~\ref{rootthm} and \eqref{functional}.
\end{proof}

\begin{proposition}\label{criticalnon}
At $p=p_*$ the sharp inequality is not attained. More precisely, the normalized sequence defined by equality at each step of \eqref{limitrec} is decreasing and satisfies $y_n\sim K n^{-1/p}$ for some $K>0$.
\end{proposition}
\begin{proof}
Fix $p=p_*$. Suppose $y\in\dec$, $y_1=1$, satisfies $\|Ty\|_p=M_p\|y\|_p$. Write $s_n,t_n$ for its means and ratios. Since $d_1=h_p$, equality in \eqref{functional} requires $\sum_{n\geq1}s_n^pg_p(t_n)=d_1$. On putting
\[
 E_n=d_n-g_p(t_n)-d_{n+1}(1-t_n/(n+1))^p\geq0,
\]
telescoping gives
\[
 \sum_{n=1}^N s_n^pg_p(t_n)=d_1-d_{N+1}s_{N+1}^p-\sum_{n=1}^Ns_n^pE_n.
\]
The left side tends to $d_1$. For each fixed $m$ and every $N\geq m$ the nonnegative quantity $s_m^pE_m$ is bounded above by $d_1-\sum_{n=1}^N s_n^pg_p(t_n)$, which tends to zero. Since $s_m>0$, we have $E_m=0$. By Lemma~\ref{uniquemax}, $t_n$ is the unique maximizing argument in \eqref{limitrec}. These arguments themselves define a decreasing sequence by Lemma~\ref{admissible}.

By \eqref{Rderiv}, for $t\geq1/p$, the expression in brackets there is bounded above by
\[
 (1/p)^{r-1}-\tfrac12 M_p^p(r/p)^{r-1}<0,
\]
since the ratio of the first term to $M_p^p(r/p)^{r-1}$ is $r^2<1/2$. Thus $R'_{p,n+1}(t)$ is bounded above by a negative constant independent of $n$. At $t=1/p$ the value of $R_{p,n+1}$ is $1+O(n^{-1})$; at $t=t_n$ it is $d_{n+1}/(n+1)\geq1$. The mean value theorem gives
\[
 t_n=1/p+O(n^{-1}).
\]
Now $\log(1-t_n/(n+1))=-1/[p(n+1)]+O(n^{-2})$. Summing and using \eqref{trec}, we obtain $s_n\sim K_0n^{-1/p}$ with $K_0>0$. Since $y_{n+1}=s_n(1-t_n)$, it follows that $y_n\sim (1-1/p)K_0n^{-1/p}$. Such a sequence cannot belong to $\ell_p$.
\end{proof}

\begin{proposition}\label{attainment}
If $p_*<p<2$, the supremum in \eqref{cone} is attained.
\end{proposition}
\begin{proof}
Write $A=A_p$ and $M=M_p$. Let $(y^{(j)})$ be a sequence in $\dec$ with $\|y^{(j)}\|_p=1$ and $\|Ty^{(j)}\|_p\to A$. On passing to a subsequence we can assume that $y^{(j)}$ converges weakly in $\ell_p$ to $y\in\dec$.  Applying \eqref{boundary} to $y^{(j)}$ and passing to the limit gives $A^p\leq M^p+D_p y_1^p$, so $y\ne0$.

For $\varepsilon>0$ write
\[
 v^{(j)}=(y^{(j)}-\varepsilon)_+,\qquad
 w^{(j)}=\min(y^{(j)},\varepsilon).
\]
Both sequences belong to $\dec$. Since $y^{(j)}_n\leq n^{-1/p}$, the supports of $v^{(j)}$ lie in a fixed finite set. Thus $v^{(j)}\to v=(y-\varepsilon)_+$ in norm. The inequality $\|v^{(j)}\|_p^p+\|w^{(j)}\|_p^p\leq1$ and \eqref{boundary} give
\[
 \limsup_j\|Tw^{(j)}\|_p^p
 \leq M^p(1-\|v\|_p^p)+D_p\varepsilon^p.
\]
Since $y^{(j)}-y=w^{(j)}+v^{(j)}-y$, the triangle inequality and the boundedness of $T$ give
\[
 \limsup_j\|T(y^{(j)}-y)\|_p
 \leq [M^p(1-\|v\|_p^p)+D_p\varepsilon^p]^{1/p}
     +\|T(v-y)\|_p.
\]
Letting $\varepsilon\downarrow0$, we obtain
\begin{equation}\label{defect}
 \limsup_j\|T(y^{(j)}-y)\|_p^p\leq M^p(1-\|y\|_p^p).
\end{equation}
The Br\'ezis--Lieb lemma \cite[Theorem~1]{BL}, applied to $Ty^{(j)}$ (which converges coordinatewise to $Ty$), gives
\[
 A^p=\|Ty\|_p^p+\lim_j\|T(y^{(j)}-y)\|_p^p
 \leq A^p\|y\|_p^p+M^p(1-\|y\|_p^p).
\]
Since $A>M$, we have $\|y\|_p=1$. The preceding inequality now gives $\|Ty\|_p=A$.
\end{proof}

\subsection{Conclusion of the proof}
\begin{proof}[Proof of Theorem~\ref{main}]
Theorem~\ref{rootthm} and its proof establish the existence and uniqueness of $p_*$ and the asserted comparison of $A_p$ with $M_p$ on $(1,2)$. Propositions~\ref{strictboundary} and \ref{criticalnon} exclude nonzero extremizers for $p\leq p_*$. Proposition~\ref{attainment} gives an extremizer for $p>p_*$. The correspondence in Lemma~\ref{reduction} transfers these assertions to \eqref{ineq}.
\end{proof}

\section{The best constant}\label{finite_sec}
\subsection{Finite-dimensional restrictions}
Truncation gives increasing lower bounds for $A_p$. The point of the following estimate is that the error can be controlled independently of the sequence being truncated.
For $1<p<2$ and $N\in\mathbb N$, let $A_{p,N}$ be the maximum of $\|Ty\|_p/\|y\|_p$ over the nonzero elements of $\dec$ supported on $[1,N]$. \begin{lemma}\label{finiteform}
The maximum exists. If $S_n=\sum_{k=1}^n y_k$ and $Z_N(p)=\sum_{n=N}^\infty n^{-p}$, then
\begin{equation}\label{finitequotient}
 A_{p,N}^p=\max_{1=y_1\geq\cdots\geq y_N\geq0}
 \frac{\sum_{n<N}(S_n/n-y_{n+1})^p+S_N^p Z_N(p)}{\sum_{n=1}^N y_n^p}.
\end{equation}
Moreover, $A_{p,N}\uparrow A_p$.
\end{lemma}
\begin{proof}
Normalize by $y_1=1$. The admissible tuples form a compact set and the denominator is at least one. For $n<N$ we have $(Ty)_n=S_n/n-y_{n+1}$, while for $n\geq N$ we have $(Ty)_n=S_N/n$. This gives \eqref{finitequotient} and the existence of the maximum. The admissible sets increase with $N$, and truncation in $\ell_p$, together with boundedness of $T$, gives convergence to $A_p$.
\end{proof} 

\begin{theorem}\label{finite}
Let $H_N=\sum_{n=1}^N1/n$ and $p'=p/(p-1)$. For $1<p<2$,
\begin{equation}\label{finerror}
 0\leq A_p^p-\max(M_p^p,A_{p,N}^p)\leq\frac{D_p+p(p')^{p+1}}{H_N}.
\end{equation}
\end{theorem}
\begin{proof}
Let $y\in\dec$ have norm one and put $B=\max(M_p,A_{p,N})$. For $1\leq m\leq N$ cut $y$ at height $y_{m+1}$, writing
\[
 v_n=(y_n-y_{m+1})_+,\qquad w_n=\min(y_n,y_{m+1}).
\]
Then $y=v+w$, $v,w\in\dec$, and $\|v\|_p^p+\|w\|_p^p\leq1$. The sequence $v$ is supported on $[1,m]$, and $Tw$ vanishes through $m$. For $n>m$, $(Tv)_n\leq S_m/n$ and $0\leq(Tw)_n\leq(Ty)_n$.

For $a,b\geq0$, subadditivity of $z^{p-1}$ and integration give
$(a+b)^p\leq a^p+b^p+pab^{p-1}$. Use this coordinatewise with $a=(Tv)_n$, $b=(Tw)_n$, and use \eqref{boundary} for $w$ to get
\begin{equation}\label{cut}
 \|Ty\|_p^p\leq B^p+D_p y_{m+1}^p+pS_m\sum_{n>m}\frac{(Ty)_n^{p-1}}{n}.
\end{equation}
Multiply by $1/m$ and sum over $m\leq N$. The contribution of the first error term is at most $D_p$. For the mixed term, interchanging the sums and observing that $n^{-1}\sum_{m<n}S_m/m\leq (C^2y)_n$, we obtain the bound
\[
 p\sum_{n\geq1}(Ty)_n^{p-1}(C^2y)_n
 \leq p\|Ty\|_p^{p-1}\|C^2y\|_p\leq p(p')^{p+1},
\]
by H\"older's inequality and $0\leq Ty\leq Cy$. Divide by $H_N$ and take the supremum in $y$. 

\end{proof}

\subsection{Strictness of the zeta bound}
The first unit vector gives the sharp bound when $p\geq2$. We begin by showing why no sequence of finite support can play the same role when $1<p<2$.

\begin{proposition}\label{strictzeta}
For every $1<p<2$,
\[
 A_p>\zeta(p)^{1/p}.
\]
No element of $\dec$ of finite support gives the norm of $T$ on this cone.
\end{proposition}
\begin{proof}
Let $y$ be nonzero and supported on $[1,m]$, with $y_m>0$. For $N>m$ let $z$ be the characteristic sequence of $[m+1,N]$. Then $y+\varepsilon z\in\dec$ for $0\leq\varepsilon\leq y_m$, and the derivative of $\|y+\varepsilon z\|_p^p$ at $\varepsilon=0$ is zero. Write $S_m=\sum_{n=1}^m y_n$. For $n\geq m$, $(Ty)_n=S_m/n$, whereas $Tz$ is zero for $n<m$, equals $-m/n$ for $m\leq n<N$, and equals $(N-m)/n$ for $n\geq N$. Hence
\begin{align*}
 \left.\frac{d}{d\varepsilon}\right|_{\varepsilon=0+}\|T(y+\varepsilon z)\|_p^p
 &=pS_m^{p-1}\left[(N-m)Z_N(p)-m\sum_{n=m}^{N-1}n^{-p}\right]\\
 &=pS_m^{p-1}[NZ_N(p)-mZ_m(p)].
\end{align*}
By the integral test, $NZ_N(p)\geq N^{2-p}/(p-1)$ tends to infinity. For large enough $N$ the derivative is positive, so the quotient increases for small positive $\varepsilon$. The first assertion follows on taking $y=e_1$.
\end{proof}

\section*{Funding}
{\setlength{\emergencystretch}{3em}
D. N\'u\~nez-Alarc\'on and D. M. Pellegrino are supported by the Conselho Nacional de Desenvolvimento Cient\'ifico e Tecnol\'ogico (CNPq, Brazil) through Grants \mbox{406457/2023-9} (CNPq/MCTI Call No.~10/2023) and \mbox{403964/2024-5} (MCTI/CNPq Call No.~16/2024). D. M. Pellegrino is also supported by CNPq Grant \mbox{305807/2025-0}.\par}

\section*{Competing interests}
The authors declare no competing interests.

\section*{AI assistance}
ChatGPT was used as an aid in the mathematical investigation and in the preparation of the manuscript.

\end{document}